\documentclass[11pt,twoside]{article}
\usepackage{theorem}
\usepackage{epsfig,amsmath,amssymb}
\usepackage{color}
\usepackage{url}
\allowdisplaybreaks[1]

\theoremstyle{plain}
\newtheorem{thm}{Theorem}[section]
\newtheorem{cor}[thm]{Corollary}
\newtheorem{lem}[thm]{Lemma}

\newtheorem{rem}[thm]{Remark}

\numberwithin{equation}{section}
\begin{document}
\renewcommand{\baselinestretch}{1.1}

\title{\bf On some congruence with applications \\
           to exponential sums, II}

\author{Soon-Mo Jung}

\date{\footnotesize\it
      Mathematics Section,
      College of Science and Technology,
      Hongik University, \\
      30016 Sejong, Republic of Korea \\
      \textit{E-mail}: {\tt smjung747@gmail.com}}

\maketitle
\markboth{S.-M. Jung}{S.-M. Jung}


\begin{abstract}
For integers $n \geq 3$ and odd integers
$g \not\equiv 1 \bmod 2^n$, we determine
$g^{\frac{1}{2} \omega_g(2^n)}$ modulo $2^n$, where
$\omega_g(2^n)$ is the multiplicative order of $g$ modulo
$2^n$.
We then give necessary and sufficient conditions for the
vanishing of the complete exponential sum
$\sum\limits_{k=1}^{\omega_g(2^n)} e^{2\pi iw g^k/2^n}$ for
odd $g \not\in \{ -1, 1 \}$ and nonzero integers $w$.
We also obtain exact values for certain numbers of summands
and upper bounds for incomplete exponential sums.
This revision of our earlier paper corrects errors in several
statements and proofs and extends the results to incomplete
exponential sums.
\end{abstract}


{\footnotesize {\bf 2020 Mathematics Subject Classification.} 
Primary 11A07, 11L03; Secondary 11L07, 11L26.

\normalsize


\section{Introduction}
\label{sec:1}

Congruences provide a useful tool for studying multiplicative
orders and exponential sums.
In particular, the powers of an odd integer modulo $2^n$ can
be analyzed through their multiplicative order.

Such congruence properties can also be used to establish the
vanishing of complete exponential sums.
For related results on exponential sums, see, for example,
\cite{korobov,5}.

Konyagin and Shparlinski \cite{konyagin2012} studied gaps and
exponential sums associated with consecutive powers of a
primitive root modulo a prime, while Shparlinski
\cite{shparlinski2014} investigated the distribution of
exponential functions modulo a prime power.

Recent work on exponential sums includes the study of the
asymptotic distribution of sums over multiplicative subgroups
of fixed order by Untrau \cite{untrau2024}, estimates for sums
involving Mersenne numbers modulo powers of an odd prime by
Kerr, M\'{e}rai and Shparlinski \cite{kerr2022}, and bounds
for sparse exponential sums over finite fields by Garaev,
Rudnick and Shparlinski \cite{garaev2024}.
In contrast, we use elementary congruences modulo $2^n$ to
establish necessary and sufficient conditions for the
vanishing of complete exponential sums and to obtain exact
values in certain cases and upper bounds for incomplete
exponential sums.

We first determine the possible values of the half-order power
of an odd integer modulo $2^n$.
We then apply these congruences to characterize exactly when a
certain complete exponential sum is zero.

Let $g$ and $m > 0$ be relatively prime integers.
The \emph{multiplicative order} of $g$ modulo $m$ is defined
as the least positive exponent $k$ such that
$g^k \equiv 1 \bmod m$, and we will denote it by
$\omega_g(m)$, i.e.,
\begin{align*}
\omega_g(m)
= \min \big\{ k \in \mathbb{N} : g^k \equiv 1 \bmod m \big\}.
\end{align*}

In a subsequent paper, Jung, Nam and Rassias \cite{jung19}
obtained upper and lower bounds for the multiplicative orders
of odd positive integers of the forms $2^j u + 1$ and
$2^j u + 3$, where $j \geq 2$ and $u$ is an odd positive
integer.
In Theorem \ref{thm:2.7}, we give an elementary proof of an
exact formula for the multiplicative order of every odd
integer $g \not\in \{-1,1\}$ modulo $2^n$.
The main purpose of the present paper, however, is to study
complete and incomplete exponential sums using congruences
modulo powers of $2$.

In this paper, we investigate the possible values of
$g^{\frac{1}{2} \omega_g(2^n)}$ modulo $2^n$ for odd integers
$g \not\equiv 1 \bmod 2^n$ with $n \geq 3$.
The results are then applied to show that a class of
exponential sums vanishes for sufficiently large $n$.
In preparing this revision of the paper \cite{jung04} written
more than twenty years ago, we identified and corrected errors
in several statements and proofs of that paper.
We also extend the investigation to incomplete exponential
sums in Section \ref{sec:4}.


\section{Congruence modulo $2^n$}
\label{sec:2}

For a positive integer $n$ and an odd integer $g$, we recall
that the order of $g$ modulo $2^n$ is defined by
\begin{align*}
\omega_g(2^n)
= \min \big\{ k \in \mathbb{N} : g^k \equiv 1 \bmod 2^n
       \big\}.
\end{align*}


\begin{lem} \label{lem:1}
Given an $n \in \mathbb{N}$, assume that $g$ is an odd integer
such that $g \not\equiv \pm 1 \bmod 2^n$.
Then
\begin{align*}
\omega_g \big( 2^{n+1} \big) = 2 \omega_g(2^n).
\end{align*}
\end{lem}
\vspace*{5mm}

\noindent
\emph{Proof.}
Since $g \not\equiv \pm 1 \bmod 2^n$, we may write
\begin{align} \label{eq:2026-11-28a}
g^2 = 1 + a 2^s,
\end{align}
where $a$ is odd and $3 \leq s \leq n$.
Indeed, $8 \mid (g^2 - 1)$, since every odd square is
congruent to $1$ modulo $8$.
If $2^{n+1} \mid (g^2 - 1)$, then
\begin{align*}
2^{n+1} \mid (g - 1)(g + 1).
\end{align*}
Since $g$ is odd, exactly one of $g-1$ and $g+1$ is congruent
to $2$ modulo $4$.
Indeed, since $g$ is odd, we have
\begin{align*}
\begin{array}{c}
g \equiv 1 \bmod 4 \implies
g - 1 \equiv 0 \bmod 4 ~~\mbox{and}~~
g + 1 \equiv 2 \bmod 4, \vspace*{2mm}\\
g \equiv 3 \bmod 4 \implies
g - 1 \equiv 2 \bmod 4 ~~\mbox{and}~~
g + 1 \equiv 0 \bmod 4.
\end{array}
\end{align*}
Hence, the other is divisible by $2^n$, i.e.,
\begin{align*}
g \equiv 1 \bmod 2^n ~~~\mbox{or}~~~ g \equiv -1 \bmod 2^n,
\end{align*}
contrary to the hypothesis.
Hence, we may conclude that $3 \leq s \leq n$.

Using mathematical induction starting from equation
(\ref{eq:2026-11-28a}), we can prove the following congruence:
\begin{align} \label{eq:2026-11-28b}
g^{2^j} \equiv 1 + 2^{s+j-1} \bmod 2^{s+j}
\end{align}
for all $j \in \mathbb{N}$.
If $s < n$, by substituting $j = n-s$ and $j = n-s+1$ into the
congruence (\ref{eq:2026-11-28b}) respectively, we can check
the following congruences:
\begin{align*}
g^{2^{n-s}} \not\equiv 1 \bmod 2^n ~~~\mbox{and}~~~
g^{2^{n-s+1}} \equiv 1 \bmod 2^n.
\end{align*}
For $s = n$, we have $g \not\equiv 1 \bmod 2^n$ by the
hypothesis and $g^2 \equiv 1 \bmod 2^n$ by
(\ref{eq:2026-11-28a}).
In the case $s < n$, the order divides $2^{n-s+1}$ but does
not divide $2^{n-s}$; in the case $s = n$, the order is $2$.
Thus, in both cases, we obtain
\begin{align*}
\omega_g(2^n) = 2^{n-s+1}.
\end{align*}
Moreover, by (\ref{eq:2026-11-28b}) with $j = n - s + 1$ and
$j = n - s + 2$, we obtain
\begin{align*}
g^{2^{n-s+1}} \equiv 1 + 2^n \not\equiv 1 \bmod 2^{n+1}
~~~\mbox{and}~~~
g^{2^{n-s+2}} \equiv 1 + 2^{n+1} \equiv 1 \bmod 2^{n+1}.
\end{align*}
Hence $\omega_g(2^{n+1}) = 2^{n-s+2} = 2 \omega_g(2^n)$.
\hfill$\Box$


\begin{rem} \label{rem:1}
If $n \geq 2$ is an integer and $g$ is an odd integer with
$g \not\equiv \pm 1 \bmod 2^n$, then Lemma \ref{lem:1} implies
that $\omega_g(2^n) = 2 \omega_g(2^{n-1})$ provided
$g \not\equiv \pm 1 \bmod 2^{n-1}$.
If $g \equiv -1 \bmod 2^n$, then $\omega_g(2^n) = 2$.
By Euler's theorem and the definition of the multiplicative
order,
\begin{align*}
\omega_g(2^n) \mid \varphi(2^n) = 2^{n-1}.
\end{align*}
Thus $\omega_g(2^n)$ is a power of $2$.
In particular, for $n \geq 2$ and $g \not\equiv 1 \bmod 2^n$,
$\omega_g(2^n) > 1$, so $\frac{1}{2} \omega_g(2^n)$ is a
positive integer.
\end{rem}

The following lemma shows that, for each admissible $g$,
$g^{\frac{1}{2} \omega_g(2^n)}$ is congruent to one of three
possible values modulo $2^n$.
As shown in Lemmas \ref{lem:3} and \ref{lem:4} below, the
values $-1$ and $2^{n-1} - 1$ occur precisely when
$g \equiv -1 \bmod 2^n$ and $g \equiv 2^{n-1} - 1 \bmod 2^n$,
respectively.
Thus, all three values in Lemma \ref{lem:2} are possible
(take $g = -1$, $2^{n-1} - 1$, or $2^{n-1} + 1$, respectively,
each of order $2$ modulo $2^n$).


\begin{lem} \label{lem:2}
Assume that $n \geq 3$ is an integer and $g$ is an odd integer
with $g \not\equiv 1 \bmod 2^n$.
Every solution of the following congruence
\begin{align*}
x \equiv g^{\frac{1}{2} \omega_g(2^n)} \bmod 2^n
\end{align*}
is congruent to one of $\{ -1, 2^{n-1} - 1, 2^{n-1} + 1 \}$
modulo $2^n$.
\end{lem}
\vspace*{5mm}

\noindent
\emph{Proof.}
Since $g$ is odd, so is $g^{\frac{1}{2} \omega_{g}(2^{n})}$.
Set
\begin{align} \label{eq:sm1}
g^{\frac{1}{2} \omega_g(2^n)} = a 2^{n-1} + 2k + 1,
\end{align}
where $a$ and $k$ are some integers with $0 \leq k < 2^{n-2}$.
It then follows from (\ref{eq:sm1}) and the definition of
$\omega_g(2^n)$ that
\begin{align*}
2^n \big( a^2 2^{n-2} + a (2k + 1) \big) + 4 k^2 + 4k + 1
& =      \big( a 2^{n-1} + 2k + 1 \big)^2 \\
& =      g^{\omega_g(2^n)}  \\
& \equiv 1 \bmod 2^n.
\end{align*}
Therefore, we get $2^n \mid (4 k^2 + 4k)$, i.e.,
\begin{align} \label{eq:2026-12-3a}
2^{n-2} \mid k (k + 1).
\end{align}

$(a)$ Suppose $k$ is odd.
Then, $k + 1$ is even.
Hence, it follows from (\ref{eq:2026-12-3a}) that
$2^{n-2} \mid (k + 1)$.
Since $1 \leq k + 1 \leq 2^{n-2}$, we conclude that
$k + 1 = 2^{n-2}$.
Due to (\ref{eq:sm1}), we have
\begin{align*}
g^{\frac{1}{2} \omega_g(2^n)} + 1 = (a + 1) 2^{n-1}.
\end{align*}
If we square both sides of the last equality, then we obtain
\begin{align*}
g^{\omega_g(2^n)} + 2 g^{\frac{1}{2} \omega_g(2^n)} + 1
= (a + 1)^2 2^{2n-2}.
\end{align*}

Since $g^{\omega_g(2^n)} \equiv 1 \bmod 2^n$, it follows from
the last equality that
$2 + 2 g^{\frac{1}{2} \omega_g(2^n)} \equiv 0 \bmod 2^n$,
i.e.,
$1 + g^{\frac{1}{2} \omega_g(2^n)} \equiv 0 \bmod 2^{n-1}$.
By (\ref{eq:sm1}) and the last congruence, we have
$k + 1 \equiv 0 \bmod 2^{n-2}$, i.e., there exists an integer
$b$ such that $k = b 2^{n-2} - 1$.
If $a + b$ is even, it then follows from (\ref{eq:sm1}) that
$g^{\frac{1}{2} \omega_g(2^n)} \equiv -1 \bmod 2^n$.
If $a + b$ is odd, we obtain
$g^{\frac{1}{2} \omega_g(2^n)} \equiv 2^{n-1} - 1 \bmod 2^n$.

$(b)$ Now, suppose $k$ is even.
Then, it follows from (\ref{eq:2026-12-3a}) that
$2^{n-2} \mid k$.
Since $0 \leq k < 2^{n-2}$, we must have $k = 0$.
Then, by (\ref{eq:sm1}), we obtain
\begin{align*}
g^{\frac{1}{2} \omega_g(2^n)} = a 2^{n-1} + 1.
\end{align*}
If $a$ is even, then
$g^{\frac{1}{2} \omega_g(2^n)} \equiv 1 \bmod 2^n$ and
$\frac{1}{2} \omega_g(2^n) < \omega_g(2^n)$, a contradiction
to the definition of $\omega_g(2^n)$.
Hence, $a$ is odd and
$g^{\frac{1}{2} \omega_g(2^n)} \equiv 2^{n-1} + 1 \bmod 2^n$.
\hfill$\Box$
\vspace*{5mm}

Lemma \ref{lem:2} does not deny the possibility of
$g^{\frac{1}{2} \omega_g(2^n)} \equiv -1 \bmod 2^n$.
The following lemma shows that this occurs only when
$g \equiv -1 \bmod 2^n$.

The order identity used in the proof in \cite{jung04} does not
hold in general.
For example, $g = 7$ and $n = 4$ give
$\omega_7(16) = 2 \neq 4 \omega_7(4) = 8$.
Nevertheless, as the following proof shows, the original
conclusion of Lemma \ref{lem:3} is still valid.


\begin{lem} \label{lem:3}
Assume that $n \geq 3$ is an integer and $g$ is an odd integer
with $g \not\equiv 1 \bmod 2^n$.
If the congruence
\begin{align*}
g^{\frac{1}{2} \omega_g(2^n)} \equiv -1 \bmod 2^n
\end{align*}
holds, then $\omega_g(2^n) = 2$ and $g \equiv -1 \bmod 2^n$.
\end{lem}
\vspace*{5mm}

\noindent
\emph{Proof.}
Since $g$ is odd, $g^2 \equiv 1 \bmod 8$.
Using mathematical induction starting from the last congruence,
we can prove
\begin{align*}
g^{2^{n-2}} \equiv 1 \bmod 2^n
\end{align*}
for any integer $n \geq 3$.
Thus $\omega_g(2^n)$ divides $2^{n-2}$ and is a power of $2$.
If $\omega_g(2^n) \geq 4$, then $\frac{1}{2} \omega_g(2^n)$ is
even, whence
\begin{align*}
g^{\frac{1}{2} \omega_g(2^n)}
=      \big( g^2 \big)^{\frac{1}{4} \omega_g(2^n)}
\equiv 1 \bmod 8,
\end{align*}
since $g^2 \equiv 1 \bmod 8$, and hence
\begin{align*}
g^{\frac{1}{2} \omega_g(2^n)} \equiv 1 \bmod 4,
\end{align*}
contrary to the assumed congruence
$g^{\frac{1}{2} \omega_g(2^n)} \equiv -1 \bmod 2^n$.
Therefore $\omega_g(2^n) = 2$, and the assumed congruence
implies $g \equiv -1 \bmod 2^n$.
\hfill$\Box$
\vspace*{5mm}

Lemma \ref{lem:2} also allows the possibility that
$g^{\frac{1}{2} \omega_g(2^n)} \equiv 2^{n-1} - 1 \bmod 2^n$.
The following lemma gives a necessary and sufficient condition
for this congruence to hold.


\begin{lem} \label{lem:4}
Assume that $n \geq 3$ is an integer and $g$ is an odd integer
with $g \not\equiv 1 \bmod 2^n$.
The congruence
\begin{align*}
g^{\frac{1}{2} \omega_g(2^n)} \equiv 2^{n-1} - 1 \bmod 2^n
\end{align*}
holds if and only if $g \equiv 2^{n-1} - 1 \bmod 2^n$.
\end{lem}
\vspace*{5mm}

\noindent
\emph{Proof.}
Since $g^2 \equiv 1 \bmod 8$, we have
\begin{align*}
g^{2^{n-2}} \equiv 1 \bmod 2^n
\end{align*}
for every integer $n \geq 3$
(see the proof of Lemma \ref{lem:3}).
Thus, $\omega_g(2^n)$ is a power of $2$.

$(a)$ Assume that
$g^{\frac{1}{2} \omega_g(2^n)} \equiv 2^{n-1} - 1 \bmod 2^n$.
If $\frac{1}{2} \omega_g(2^n)$ were even, then
\begin{align*}
g^{\frac{1}{2} \omega_g(2^n)}
=      \big( g^2 \big)^{\frac{1}{4} \omega_g(2^n)}
\equiv 1 \bmod 8,
\end{align*}
since $g^2 \equiv 1 \bmod 8$, and hence
\begin{align*}
g^{\frac{1}{2} \omega_g(2^n)} \equiv 1 \bmod 4,
\end{align*}
contrary to $2^{n-1} - 1 \equiv -1 \bmod 4$.
Hence, it follows that $\frac{1}{2} \omega_g(2^n) = 1$, so the
assumed congruence yields $g \equiv 2^{n-1} - 1 \bmod 2^n$.

$(b)$ Conversely, assume that $g \equiv 2^{n-1} - 1 \bmod 2^n$.
Then
\begin{align*}
g^2 \equiv (2^{n-1} - 1)^2 \equiv 1 \bmod 2^n.
\end{align*}
Since $g \not\equiv 1 \bmod 2^n$, we have $\omega_g(2^n) = 2$,
and hence
\begin{align*}
g^{\frac{1}{2} \omega_g(2^n)}
\equiv g \equiv 2^{n-1} - 1 \bmod 2^n,
\end{align*}
which completes the proof.
\hfill$\Box$
\vspace*{5mm}

The following theorem combines Lemmas \ref{lem:2},
\ref{lem:3}, and \ref{lem:4} to determine
$g^{\frac{1}{2} \omega_g(2^n)}$ modulo $2^n$.


\begin{thm} \label{thm:5}
Let $n \geq 3$ be a given integer and let $g$ be a given odd
integer.
\begin{itemize}
\item[$(a)$] If $g \not\equiv \pm 1 \bmod 2^n$ and
             $g \not\equiv 2^{n-1} - 1 \bmod 2^n$, then
             \begin{align*}
             g^{\frac{1}{2} \omega_g(2^n)} \equiv 2^{n-1} + 1
             \bmod 2^n.
             \end{align*}
\item[$(b)$] If $g \equiv -1 \bmod 2^n$, then
             \begin{align*}
             g^{\frac{1}{2} \omega_g(2^n)} \equiv -1
             \bmod 2^n.
             \end{align*}
\item[$(c)$] If $g \equiv 2^{n-1} - 1 \bmod 2^n$, then
             \begin{align*}
             g^{\frac{1}{2} \omega_g(2^n)} \equiv 2^{n-1} - 1
             \bmod 2^n.
             \end{align*}
\end{itemize}
\end{thm}
\vspace*{5mm}

\noindent
\emph{Proof.}
By Lemma \ref{lem:2}, the expression in $(a)$ is congruent to
$-1$, $2^{n-1} - 1$, or $2^{n-1} + 1$ modulo $2^n$.
Lemmas \ref{lem:3} and \ref{lem:4} exclude the first two
possibilities, respectively.
Thus $(a)$ holds.
For $(b)$, $g \equiv -1 \bmod 2^n$ gives $\omega_g(2^n) = 2$.
Finally, $(c)$ follows from Lemma \ref{lem:4}.
\hfill$\Box$
\vspace*{5mm}

We now determine the exact multiplicative order of an odd
integer modulo $2^n$.
For a nonzero integer $w$, we write
$d(w) = \max \{ k \in \mathbb{N}_0 : 2^k \mid w \}$.


\begin{thm} \label{thm:2.7}
Let $n \geq 2$ be an integer and let $g \not\in \{ -1, 1 \}$
be an odd integer.
\begin{itemize}
\item[$(a)$] If $g \equiv 1 \bmod 4$, then
             \begin{align*}
             \omega_g(2^n)
             = \left\{
             \begin{array}{ll}
             1 & (\mbox{for}~ n \leq d(g-1)), \vspace*{2mm}\\
             2^{n-d(g-1)} & (\mbox{for}~ n > d(g-1)).
             \end{array}
             \right.
             \end{align*}
\item[$(b)$] If $g \equiv 3 \bmod 4$, then
             \begin{align*}
             \omega_g(2^n)
             = \left\{
             \begin{array}{ll}
             2 & (\mbox{for}~ n \leq d(g+1) + 1),
             \vspace*{2mm}\\
             2^{n-d(g+1)} & (\mbox{for}~ n > d(g+1) + 1).
             \end{array}
             \right.
             \end{align*}
\end{itemize}
\end{thm}
\vspace*{5mm}

\noindent
\emph{Proof.}
$(a)$ Since $g \equiv 1 \bmod 4$, we have $d(g-1) \geq 2$.
If $n \leq d(g-1)$, then $g \equiv 1 \bmod 2^n$, so
$\omega_g(2^n) = 1$.
By the definition of $d(g-1)$, we have
\begin{align*}
g \equiv 1 + 2^{d(g-1)} \bmod 2^{d(g-1)+1}.
\end{align*}
Squaring both sides gives $g^2 \equiv 1 \bmod 2^{d(g-1)+1}$.
Hence, we obtain
\begin{align*}
\omega_g \big( 2^{d(g-1)+1} \big) = 2.
\end{align*}
For every integer $m \geq d(g-1) + 1$, we have
$g \not\equiv 1 \bmod 2^m$ and, since $g \equiv 1 \bmod 4$,
$g \not\equiv -1 \bmod 2^m$.
Applying Lemma \ref{lem:1} with $m$ in place of its index $n$,
we obtain
\begin{align*}
\omega_g \big( 2^{m+1} \big) = 2 \omega_g(2^m)
\end{align*}
for every $m \geq d(g-1) + 1$.
For $n > d(g-1) + 1$, applying this equality successively for
$m \in \{ d(g-1) + 1, d(g-1) + 2, \ldots, n-1 \}$, and
including the case $n = d(g-1) + 1$ established above, we
obtain
\begin{align*}
\omega_g(2^n)
= 2^{n-d(g-1)-1} \omega_g \big( 2^{d(g-1)+1} \big)
= 2^{n-d(g-1)}
\end{align*}
for all $n \geq d(g-1) + 1$.

$(b)$ Since $g \equiv 3 \bmod 4$, we have $d(g-1) = 1$ and
$d(g+1) \geq 2$.
By the definition of $d(g-1)$ and $d(g+1)$, we have
\begin{align*}
g^2 - 1 = (g-1)(g+1) = 2^{d(g+1)+1} u,
\end{align*}
where $u$ is odd.
Thus, if $2 \leq n \leq d(g+1) + 1$, then
\begin{align*}
g^2 \equiv 1 \bmod 2^n ~~~\mbox{and}~~~
g \not\equiv 1 \bmod 2^n,
\end{align*}
so $\omega_g(2^n) = 2$.
For every integer $m \geq d(g+1) + 1$, the definition of
$d(g+1)$ gives $g \not\equiv -1 \bmod 2^m$.
Moreover, $g \equiv 3 \bmod 4$ implies
$g \not\equiv 1 \bmod 2^m$.
Applying Lemma \ref{lem:1} with $m$ in place of its index $n$,
we obtain
\begin{align*}
\omega_g \big( 2^{m+1} \big) = 2 \omega_g(2^m)
\end{align*}
for every $m \geq d(g+1) + 1$.
Since $\omega_g(2^n) = 2$ for $2 \leq n \leq d(g+1) + 1$ as
shown above, taking $n = d(g+1) + 1$ gives
\begin{align*}
\omega_g \big( 2^{d(g+1)+1} \big) = 2.
\end{align*}
For $n > d(g+1) + 1$, applying this equality successively for
$m \in \{ d(g+1) + 1, d(g+1) + 2, \ldots, n-1 \}$, and
including the case $n = d(g+1) + 1$ established above, we
obtain
\begin{align*}
\omega_g(2^n)
= 2^{n-d(g+1)-1} \omega_g \big( 2^{d(g+1)+1} \big)
= 2^{n-d(g+1)}
\end{align*}
for all $n \geq d(g+1) + 1$.
This completes the proof.
\hfill$\Box$


\section{Complete exponential sums}
\label{sec:3}

For any nonzero integer $w$, we denote by $d(w)$ the
\emph{greatest exponent} $k$ of $2$ satisfying $2^k \mid w$,
i.e., $d(w) = \max \{ k \in \mathbb{N}_0 : 2^k \mid w \}$, and
we use the notation $2^{d(w)} \parallel w$.


\begin{rem} \label{rem:2}
Every nonzero integer $w$ can be represented by
$w = 2^{d(w)} w_0$, where $w_0$ is an odd integer.
\end{rem}

The following theorem gives necessary and sufficient
conditions for the complete exponential sum to vanish.
A related result was obtained by Korobov \cite{korobov}.


\begin{thm} \label{thm:6}
Let $g \not\in \{ -1, 1 \}$ be an odd integer, let $w$ be a
nonzero integer, and let $n \in \mathbb{N}$.
Then
\begin{align*}
\sum_{k=1}^{\omega_g(2^n)} e^{2\pi iw g^k/2^n} = 0
\end{align*}
if and only if one of the following conditions holds:
\begin{itemize}
\item[$(a)$] $g \equiv 1 \bmod 4$ and
             $n \geq d(w) + d(g-1) + 1$;
\item[$(b)$] $g \equiv 3 \bmod 4$ and either $n = d(w) + 2$ or
             $n \geq d(w) + d(g+1) + 2$.
\end{itemize}
\end{thm}
\vspace*{5mm}

\noindent
\emph{Proof.}
Write $w = 2^{d(w)} w_0$, where $w_0$ is odd, as in Remark
\ref{rem:2}.
If $n \leq d(w)$, then
\begin{align*}
\sum_{k=1}^{\omega_g(2^n)} e^{2\pi iw g^k/2^n}
= \omega_g(2^n) \neq 0.
\end{align*}
Suppose $n > d(w)$ and put $m = n - d(w)$.
Since $2^m \mid 2^n$, the definition of multiplicative order
gives $\omega_g(2^m) \mid \omega_g(2^n)$.
Hence, we obtain
\begin{align} \label{eq:sm4}
\sum_{k=1}^{\omega_g(2^n)} e^{2\pi iw g^k/2^n}
= \frac{\omega_g(2^n)}{\omega_g(2^m)}
  \sum_{k=1}^{\omega_g(2^m)} e^{2\pi iw_0 g^k/2^m}.
\end{align}
Thus it suffices to consider odd $w_0$ and the modulus $2^m$.

$(a)$ Suppose $g \equiv 1 \bmod 4$.
If $m \leq d(g-1)$, then $g \equiv 1 \bmod 2^m$
(since $2^m \mid 2^{d(g-1)} \mid (g-1)$).
Since $\omega_g(2^m) = 1$, we have
\begin{align*}
\sum_{k=1}^{\omega_g(2^m)} e^{2\pi iw_0 g^k/2^m}
= e^{2\pi iw_0 / 2^m} \neq 0.
\end{align*}

If $m \geq d(g-1) + 1$, write $g = 1 + 2^{d(g-1)} u$, where
$u$ is odd.
Using mathematical induction starting from the last equation,
we can prove
\begin{align*}
g^{2^j} \equiv 1 + 2^{d(g-1) + j} \bmod 2^{d(g-1) + j + 1}
\end{align*}
for all integers $j \geq 0$.
Indeed, taking $j = m - d(g-1) - 1$ and $j = m - d(g-1)$ in
the preceding congruence gives
\begin{align*}
g^{2^{m-d(g-1)-1}} \equiv 1 + 2^{m-1} \not\equiv 1 \bmod 2^m
~~~\mbox{and}~~~
g^{2^{m-d(g-1)}} \equiv 1 \bmod 2^m.
\end{align*}
Since the order divides $2^{m-d(g-1)}$ but not
$2^{m-d(g-1)-1}$, we obtain
\begin{align*}
\omega_g(2^m) = 2^{m-d(g-1)} ~~~\mbox{and}~~~
g^{\frac{1}{2} \omega_g(2^m)} \equiv 1 + 2^{m-1} \bmod 2^m.
\end{align*}
Since $w_0 g^k$ is odd, the preceding congruence gives
\begin{align*}
\begin{array}{c}
w_0 g^{k+\frac{1}{2} \omega_g(2^m)}
\equiv w_0 g^k (1 + 2^{m-1}) \bmod 2^m, \vspace*{2mm}\\
w_0 g^k 2^{m-1} \equiv 2^{m-1} \bmod 2^m.
\end{array}
\end{align*}
Hence, we have
\begin{align} \label{eq:sm3}
w_0 g^{k+\frac{1}{2} \omega_g(2^m)}
\equiv w_0 g^k + 2^{m-1} \bmod 2^m.
\end{align}
We pair the terms indexed by $k$ and
$k + \frac{1}{2} \omega_g(2^m)$ for
$1 \leq k \leq \frac{1}{2} \omega_g(2^m)$.
It follows from (\ref{eq:sm3}) that
\begin{align*}
\sum_{k=1}^{\omega_g(2^m)} e^{2\pi iw_0 g^k/2^m}
= \sum_{k=1}^{\frac{1}{2} \omega_g(2^m)}
  e^{2\pi iw_0 g^k/2^m} \big( 1 + e^{\pi i} \big)
= 0.
\end{align*}

$(b)$ Suppose $g \equiv 3 \bmod 4$.
Then we have $\omega_g(2) = 1$.
Since $w_0 g$ is odd, $e^{\pi iw_0 g} = -1$, so the inner sum
in (\ref{eq:sm4}) is nonzero for $m = 1$.

For $m = 2$, the congruence $g \equiv -1 \bmod 4$ gives
$\omega_g(4) = 2$ and $g^2 \equiv 1 \bmod 4$.
Thus
\begin{align*}
\sum_{k=1}^{\omega_g(4)} e^{2\pi iw_0 g^k / 4}
= e^{2\pi iw_0 g / 4} + e^{2\pi iw_0 / 4}
= e^{2\pi iw_0 / 4} \big( e^{-\pi iw_0} + 1 \big)
= 0.
\end{align*}

Suppose $3 \leq m \leq d(g+1) + 1$.
By the definition of $d(g+1)$,
$2^{m-1} \mid 2^{d(g+1)} \mid (g+1)$; hence
$g \equiv -1 \bmod 2^{m-1}$.
It follows that $g^2 \equiv 1 \bmod 2^m$, since
$g^2 - 1 = (g-1)(g+1)$ and $2 \mid (g-1)$.
Moreover, $g \not\equiv 1 \bmod 2^m$, so $\omega_g(2^m) = 2$.
If the two terms of the inner sum in (\ref{eq:sm4}) canceled,
then
\begin{align*}
e^{2\pi iw_0 g / 2^m} = -e^{2\pi iw_0 / 2^m} \implies
w_0 (g - 1) \equiv 2^{m-1} \bmod 2^m \implies
g \equiv 1 \bmod 2^{m-1},
\end{align*}
because $w_0$ is odd.
This contradicts $g \equiv -1 \bmod 2^{m-1}$, as $m \geq 3$.
Thus the inner sum is nonzero.

Finally, suppose $m \geq d(g+1) + 2$.
Since $g \equiv 3 \bmod 4$, we have $d(g-1) = 1$.
The identity $g^2 - 1 = (g+1)(g-1)$ therefore gives
\begin{align*}
\begin{array}{c}
d \big( g^2 - 1 \big) = d(g + 1) + d(g - 1) = d(g + 1) + 1,
\vspace*{2mm}\\
g^{2^j} \equiv 1 + 2^{d(g+1)+j} \bmod 2^{d(g+1)+j+1}
\end{array}
\end{align*}
for all $j \in \mathbb{N}$, where the second congruence
follows by applying mathematical induction starting from
$g^2 = 1 + 2^{d(g+1)+1} u$ with $u$ odd.
Taking $j = m - d(g+1) - 1$ and $j = m - d(g+1)$ gives
\begin{align*}
\begin{array}{c}
g^{2^{m-d(g+1)-1}} \equiv 1 + 2^{m-1} \not\equiv 1 \bmod 2^m,
\vspace*{2mm}\\
g^{2^{m-d(g+1)}} \equiv 1 \bmod 2^m.
\end{array}
\end{align*}
Consequently, $\omega_g(2^m) = 2^{m-d(g+1)}$ and
$g^{\frac{1}{2} \omega_g(2^m)} \equiv 1 + 2^{m-1} \bmod 2^m$.
As $w_0 g^k$ is odd, this yields
$w_0 g^{k + \frac{1}{2} \omega_g(2^m)}
 \equiv w_0 g^k + 2^{m-1} \bmod 2^m$,
exactly as in (\ref{eq:sm3}).
Pairing the terms as in $(a)$, we obtain that the inner sum in
(\ref{eq:sm4}) is zero.

By (\ref{eq:sm4}) and $m = n - d(w)$, the above cases show
that
\begin{align*}
\sum_{k=1}^{\omega_g(2^n)} e^{2\pi iw g^k / 2^n} = 0
\end{align*}
whenever $(a)$ or $(b)$ holds.
Conversely, if neither $(a)$ nor $(b)$ holds, then either
$n \leq d(w)$, or $n > d(w)$ and one of the following holds:
\begin{align*}
\begin{array}{c}
g \equiv 1 \bmod 4 ~~~\mbox{and}~~~ 1 \leq m \leq d(g-1);
\vspace*{2mm}\\
g \equiv 3 \bmod 4 ~~~\mbox{and}~~~
\big( m = 1 ~~\mbox{or}~~ 3 \leq m \leq d(g+1) + 1 \big).
\end{array}
\end{align*}
In all these cases, we have already proved that
\begin{align*}
\sum_{k=1}^{\omega_g(2^n)} e^{2\pi iw g^k / 2^n} \neq 0.
\end{align*}
This proves the necessity of $(a)$ or $(b)$ and completes the
proof.
\hfill$\Box$


\section{Incomplete exponential sums}
\label{sec:4}

Let $g \not\in \{ -1, 1 \}$ be an odd integer, let $w \neq 0$
be an integer, and let $n \in \mathbb{N}$.
For an integer $N$ with $1 \leq N < \omega_g(2^n)$, we
consider the incomplete exponential sum
\begin{align} \label{eq:4.1}
\sum_{k=1}^N e^{2\pi iw g^k/2^n}.
\end{align}
Theorem \ref{thm:6} determines when the corresponding complete
sum vanishes.
We first reduce (\ref{eq:4.1}) to the period of its summands.


\begin{thm} \label{thm:4.1}
Let $g \not\in \{ -1, 1 \}$ be an odd integer, let $w$ be a
nonzero integer, and let $n \in \mathbb{N}$.
Let $N$ be an integer with $1 \leq N < \omega_g(2^n)$.
\begin{itemize}
\item[$(a)$] If $n \leq d(w)$, then
             \begin{align} \label{eq:4.2}
             \sum_{k=1}^N e^{2\pi iw g^k/2^n} = N.
             \end{align}
\item[$(b)$] If $n > d(w)$, write $w = 2^{d(w)} w_0$, where
             $w_0$ is odd, and put $m = n - d(w)$.
             There exist unique integers $q \geq 0$ and
             $0 \leq r < \omega_g(2^m)$ such that
             \begin{align} \label{eq:4.3}
             N = q \omega_g(2^m) + r.
             \end{align}
             Then
             \begin{align} \label{eq:4.4}
             \sum_{k=1}^N e^{2\pi iw g^k/2^n}
             = q \sum_{k=1}^{\omega_g(2^m)}
               e^{2\pi iw_0 g^k/2^m} +
               \sum_{k=1}^r e^{2\pi iw_0 g^k/2^m},
             \end{align}
             where the last sum is $0$ when $r = 0$.
\end{itemize}
\end{thm}
\vspace*{5mm}

\noindent
\emph{Proof.}
If $n \leq d(w)$, then $2^n \mid w$ and every summand in
(\ref{eq:4.1}) equals $1$, proving (\ref{eq:4.2}).
If $n > d(w)$, then
\begin{align*}
e^{2\pi iw g^k/2^n} = e^{2\pi iw_0 g^k/2^m} ~~~\mbox{and}~~~
g^{k+\omega_g(2^m)} \equiv g^k \bmod 2^m.
\end{align*}
By the preceding congruence,
\begin{align*}
\begin{array}{c}
\dfrac{w_0}{2^m} \big( g^{k+\omega_g(2^m)} - g^k \big)
\in \mathbb{Z}, \vspace*{2mm}\\
e^{2\pi iw_0 g^{k+\omega_g(2^m)}/2^m} = e^{2\pi iw_0 g^k/2^m}.
\end{array}
\end{align*}
Hence the summands in (\ref{eq:4.1}) have period
$\omega_g(2^m)$.
Dividing $N$ as in (\ref{eq:4.3}) gives (\ref{eq:4.4}).
\hfill$\Box$
\vspace*{5mm}

The following result gives an upper bound for incomplete
exponential sums when the corresponding reduced complete sum
vanishes.


\begin{thm} \label{thm:4.2}
Assume the hypotheses of Theorem \ref{thm:4.1} $(b)$, and let
$m$, $w_0$, $q$ and $r$ be as defined there.
Suppose that either
\begin{itemize}
\item[$(a)$] $g \equiv 1 \bmod 4$ and $m \geq d(g-1) + 1$, or
\item[$(b)$] $g \equiv 3 \bmod 4$ and either $m = 2$ or
             $m \geq d(g+1) + 2$.
\end{itemize}
Then
\begin{align} \label{eq:4.6}
\sum_{k=1}^N e^{2\pi iw g^k/2^n}
= \sum_{k=1}^r e^{2\pi iw_0 g^k/2^m}
= -\sum_{k=r+1}^{\omega_g(2^m)} e^{2\pi iw_0 g^k/2^m}
\end{align}
and
\begin{align} \label{eq:4.7}
\Bigg| \sum_{k=1}^N e^{2\pi iw g^k/2^n} \Bigg|
\leq \min \big\{ r, \omega_g(2^m) - r \big\}.
\end{align}
\end{thm}
\vspace*{5mm}

\noindent
\emph{Proof.}
Since $d(w_0) = 0$, condition $(a)$ or $(b)$ of this theorem
is precisely the corresponding condition of Theorem
\ref{thm:6}.
Hence, Theorem \ref{thm:6} together with (\ref{eq:sm4}) yields
\begin{align*}
\sum_{k=1}^{\omega_g(2^m)} e^{2\pi iw_0 g^k/2^m} = 0.
\end{align*}
Substituting this equality into (\ref{eq:4.4}) proves the
first equality in (\ref{eq:4.6}).
Since the reduced complete sum above is $0$, we obtain
\begin{align*}
\sum_{k=1}^r e^{2\pi iw_0 g^k/2^m}
+ \sum_{k=r+1}^{\omega_g(2^m)} e^{2\pi iw_0 g^k/2^m}
= \sum_{k=1}^{\omega_g(2^m)} e^{2\pi iw_0 g^k/2^m}
= 0,
\end{align*}
which proves the second equality in (\ref{eq:4.6}).
Since every summand has absolute value $1$, we have
\begin{align*}
\Bigg| \sum_{k=1}^r e^{2\pi iw_0 g^k/2^m} \Bigg| \leq r
~~~\mbox{and}~~~
\Bigg| \sum_{k=r+1}^{\omega_g(2^m)} e^{2\pi iw_0 g^k/2^m}
\Bigg| \leq \omega_g(2^m) - r,
\end{align*}
which together with (\ref{eq:4.6}) proves the validity of
(\ref{eq:4.7}).
This completes the proof.
\hfill$\Box$
\vspace*{5mm}

As immediate consequences of Theorem \ref{thm:4.2}, we obtain
exact values in the following three cases.
In particular, if $r = 0$, then
\begin{align} \label{eq:4.8}
\sum_{k=1}^N e^{2\pi iw g^k/2^n} = 0.
\end{align}

If $r = \omega_g(2^m) - 1$, then it follows from
(\ref{eq:4.6}) that
\begin{align} \label{eq:4.9}
\sum_{k=1}^N e^{2\pi iw g^k/2^n} = -e^{2\pi iw_0/2^m}
~~~\mbox{and}~~~
\Bigg| \sum_{k=1}^N e^{2\pi iw g^k/2^n} \Bigg| = 1.
\end{align}

If $\omega_g(2^m) \geq 3$ and $r = \omega_g(2^m) - 2$, then
\begin{align} \label{eq:4.10}
\begin{array}{c}
{\displaystyle
\sum_{k=1}^N e^{2\pi iw g^k/2^n}
= -e^{2\pi iw_0 g^{\omega_g(2^m)-1}/2^m} - e^{2\pi iw_0/2^m},}
\vspace*{2mm}\\
{\displaystyle
\Bigg| \sum_{k=1}^N e^{2\pi iw g^k/2^n} \Bigg|
= 2 \bigg|
    \cos
    \bigg(
    \frac{\pi w_0}{2^m} \big( g^{\omega_g(2^m)-1} - 1 \big)
    \bigg)
    \bigg|
< 2.}
\end{array}
\end{align}
Indeed, for $r = \omega_g(2^m) - 2$, we use (\ref{eq:4.6})
again to obtain the first formula in (\ref{eq:4.10}).
Finally,
\begin{align*}
\big| e^{i\alpha} + e^{i\beta} \big|
= 2 \bigg| \cos \frac{\alpha - \beta}{2} \bigg|,
\end{align*}
which gives the stated absolute value.
By the definition of $\omega_g(2^m)$ and the assumption
$\omega_g(2^m) \geq 3$,
\begin{align*}
g^{\omega_g(2^m)-1} \not\equiv 1 \bmod 2^m.
\end{align*}
Since $w_0$ is odd, we have
\begin{align*}
2^m \nmid w_0 \big( g^{\omega_g(2^m)-1} - 1 \big),
\end{align*}
so $\pi w_0 (g^{\omega_g(2^m)-1} - 1)/2^m$ is not an integer
multiple of $\pi$.
Hence the absolute value in (\ref{eq:4.10}) is strictly less
than $2$.


\begin{rem} \label{rem:4.3}
The estimate $(\ref{eq:4.7})$ is stronger than
$\Big| \sum\limits_{k=1}^N e^{2\pi iw g^k/2^n} \Big| \leq N$
whenever
\begin{align*}
\min \{ r, \omega_g(2^m) - r \} < N.
\end{align*}
It is particularly effective when $N$ is close to a multiple
of $\omega_g(2^m)$.
No improvement on the bound $r$ is obtained from
$(\ref{eq:4.7})$ when $r \leq \frac{1}{2} \omega_g(2^m)$.
\end{rem}


\begin{rem} \label{rem:4.4}
For $g = 5$, $w = 2$ and $n = 6$, we have $m = 5$,
$\omega_5(2^5) = 8$ and $\omega_5(2^6) = 16$.
Consequently, $(\ref{eq:4.8})$ and $(\ref{eq:4.9})$ give
\begin{align*}
\sum_{k=1}^8 e^{2\pi i\, 2 \cdot 5^k/2^6} = 0, ~~~
\sum_{k=1}^{15} e^{2\pi i\, 2 \cdot 5^k/2^6} = -e^{2\pi i/32},
~~~
\Bigg| \sum_{k=1}^{15} e^{2\pi i\, 2 \cdot 5^k/2^6} \Bigg| = 1.
\end{align*}
\end{rem}


\begin{cor} \label{cor:4.5}
Assume the hypotheses of Theorem \ref{thm:4.2}, and write
$m = n - d(w)$ and $N = q \omega_g(2^m) + r$ as there.
If either $g \equiv 1 \bmod 4$ and $m \geq d(g-1) + 2$ or
$g \equiv 3 \bmod 4$ and $m \geq d(g+1) + 3$, then
$\omega_g(2^m)$ is divisible by $4$, and
\begin{align} \label{eq:4.12}
\Bigg| \sum_{k=1}^N e^{2\pi iw g^k/2^n} \Bigg|
\leq \frac{1}{2 \sqrt{2}} \omega_g(2^m) +
     \bigg| r - \frac{1}{2} \omega_g(2^m) \bigg|.
\end{align}
In particular, when $r = \frac{1}{2} \omega_g(2^m)$,
\begin{align*}
\Bigg| \sum_{k=1}^N e^{2\pi iw g^k/2^n} \Bigg|
\leq \frac{1}{2 \sqrt{2}} \omega_g(2^m)
<    \frac{1}{2} \omega_g(2^m).
\end{align*}
\end{cor}
\vspace*{5mm}

\noindent
\emph{Proof.}
By part $(a)$ in the proof of Theorem \ref{thm:6}, if
$g \equiv 1 \bmod 4$ and $m \geq d(g-1) + 2$, then
\begin{align*}
\begin{array}{c}
\omega_g(2^m) = 2^{m-d(g-1)}, \vspace*{2mm}\\
g^{2^j} \equiv 1 + 2^{d(g-1)+j} \bmod 2^{d(g-1)+j+1}
\end{array}
\end{align*}
for every $j \geq 0$.
Taking $j = m - d(g-1) - 2 \geq 0$, we obtain
\begin{align*}
g^{\frac{1}{4} \omega_g(2^m)} \equiv 1 + 2^{m-2} \bmod 2^{m-1}.
\end{align*}

If $g \equiv 3 \bmod 4$ and $m \geq d(g+1) + 3$, then part
$(b)$ in the proof of Theorem \ref{thm:6} gives
\begin{align*}
\begin{array}{c}
\omega_g(2^m) = 2^{m-d(g+1)}, \vspace*{2mm}\\
g^{2^j} \equiv 1 + 2^{d(g+1)+j} \bmod 2^{d(g+1)+j+1}
\end{array}
\end{align*}
for all $j \in \mathbb{N}$.
Taking $j = m - d(g+1) - 2 \geq 1$, we obtain the same
congruence.

In both cases, $4 \mid \omega_g(2^m)$ and
\begin{align*}
g^{\frac{1}{4} \omega_g(2^m)} = 1 + 2^{m-2} u,
\end{align*}
where $u$ is odd.
As $w_0 g^k$ is odd, it follows that
\begin{align*}
e^{2\pi iw_0 g^{k+\frac{1}{4} \omega_g(2^m)}/2^m}
= e^{2\pi iw_0 g^k/2^m} e^{2\pi iw_0 g^k u/4} ~~~\mbox{and}~~~
e^{2\pi iw_0 g^k u/4} \in \{ i, -i \}.
\end{align*}

Finally, using the preceding relations, we obtain
\begin{align*}
\Big|
e^{2\pi iw_0 g^k/2^m} +
e^{2\pi iw_0 g^{k+\frac{1}{4} \omega_g(2^m)}/2^m}
\Big|
= \Big| e^{2\pi iw_0 g^k/2^m} \Big|
  \Big| 1 + e^{2\pi iw_0 g^k u/4} \Big|
= | 1 \pm i |
= \sqrt{2},
\end{align*}
and hence
\begin{align*}
\Bigg|
\sum_{k=1}^{\frac{1}{2} \omega_g(2^m)} e^{2\pi iw_0 g^k/2^m}
\Bigg|
\leq \sum_{k=1}^{\frac{1}{4} \omega_g(2^m)}
     \Big|
     e^{2\pi iw_0 g^k/2^m} +
     e^{2\pi iw_0 g^{k+\frac{1}{4} \omega_g(2^m)}/2^m}
     \Big|
=    \frac{1}{2 \sqrt{2}} \omega_g(2^m).
\end{align*}
Since each summand has absolute value $1$, the triangle
inequality gives
\begin{align*}
\Bigg| \sum_{k=1}^r e^{2\pi iw_0 g^k/2^m} -
       \sum_{k=1}^{\frac{1}{2} \omega_g(2^m)}
       e^{2\pi iw_0 g^k/2^m}
\Bigg|
\leq \bigg| r - \frac{1}{2} \omega_g(2^m) \bigg|.
\end{align*}
Combining this inequality with the preceding estimate and
(\ref{eq:4.6}) yields (\ref{eq:4.12}).
\hfill$\Box$


\section{Discussion}

The present paper corrects several errors in \cite{jung04} and
gives necessary and sufficient conditions for the vanishing of
complete exponential sums modulo $2^n$.
For incomplete exponential sums, the reduction to a shorter
period and the cancellation of complete periods yield exact
values in certain cases and upper bounds for the remaining
sums left after removing all complete periods.
When the reduced complete sum vanishes, the remaining sum can
also be expressed in terms of the omitted terms of one period.
This gives a useful upper bound when the remainder $r$ in
(\ref{eq:4.3}) is close to either end of the period.

Theorem \ref{thm:2.7} also sharpens the bounds for
multiplicative orders obtained in \cite{jung19}.
Indeed, if $g = 2^j u + 1$, where $j \geq 2$ and $u$ is odd,
then $d(g-1) = j$, so $\omega_g(2^n) = 2^{n-j}$ for $n \geq j$.
If $g = 2^j u + 3$ with $j \geq 3$, then
$g+1 = 4 (2^{j-2} u + 1)$ and $d(g+1) = 2$, so
$\omega_g(2^n) = 2^{n-2}$ for $n \geq 3$.
In particular, in both cases the order doubles at each step
for $n \geq j + 3$.
These exact formulas follow from elementary congruences and
help determine the periods of the exponential sums considered
in Sections \ref{sec:3} and \ref{sec:4}.

It would be interesting to determine the exact values of
non-vanishing complete exponential sums systematically and to
obtain sharper upper bounds for incomplete exponential sums
for all integers $N$ with $1 \leq N < \omega_g(2^n)$.

\end{document}